\documentclass[11pt]{article}

\usepackage[T1]{fontenc}
\usepackage{lmodern}
\usepackage{amssymb,mathtools, amsmath, amsthm}
\usepackage{booktabs}
\usepackage{enumitem}
\usepackage{microtype}
\usepackage{tikz, todonotes}
\usetikzlibrary{decorations.pathreplacing}
\usepackage[colorlinks=true,linkcolor=blue!60!black,citecolor=blue!60!black,urlcolor=blue!60!black]{hyperref}
\usepackage[capitalise,nameinlink]{cleveref}

\usepackage[letterpaper,top=2cm,bottom=2cm,left=2.2cm,right=2.2cm]{geometry}
\newtheorem{theorem}{Theorem}[section]
\newtheorem{lemma}[theorem]{Lemma}
\newtheorem{proposition}[theorem]{Proposition}

\newtheorem{conjecture}[theorem]{Conjecture}
\newtheorem{remark}[theorem]{Remark}

\numberwithin{equation}{section}

\newcommand{\ex}{\operatorname{ex}}
\newcommand{\Fq}{\mathbb{F}_q}
\newcommand{\Kx}{\mathbb{F}_q^{\times}}
\newcommand{\Z}{\mathbb{Z}}
\newcommand{\cP}{\mathcal{P}}
\newcommand{\cL}{\mathcal{L}}
\newcommand{\Zt}{\Z_{5t}}

\title{%
Dense graphs of girth five  \\ \bigskip 
\large The proof of a conjecture of Allen, Keevash, Sudakov and Verstra\"ete}

\author{Zolt\'an L\'or\'ant Nagy\thanks{E\"otv\"os Lor\'and University, Budapest, Hungary. The author is supported by the J\'anos Bolyai Scholarship of the Hungarian Academy of Sciences and by the NRDI EXCELLENCE-24 grant no.~151504 Combinatorics and Geometry. Email: \texttt{zoltan.lorant.nagy@ttk.elte.hu}}}
 \date{}

\begin{document}
\maketitle
\begin{abstract}
Let $\ex(n,\{C_3,C_4\})$ be the maximum number of edges in an $n$-vertex graph of girth at least five, and let $z(n,C_4)=(1+o(1))(n/2)^{3/2}$ be the Zarankiewicz number, the maximum number of edges in an $n$-vertex bipartite graph without four-cycles. Erd\H{o}s and Simonovits conjectured that $\ex(n,\{C_3,C_4\})=(1+o(1))\,z(n,C_4)$. Allen, Keevash, Sudakov and Verstra\"ete conjectured the opposite, namely that $\liminf_{n\to\infty}\ex(n,\{C_3,C_4\})/z(n,C_4)>~1$. We prove their conjecture. For every sufficiently large $n$ we construct a graph of girth at least five on $n$ vertices with at least $(\rho-o(1))(n/2)^{3/2}$ edges, where
$\rho>1.00078.$
The construction is coming from a perturbation of the  incidence graph of the affine plane over a finite field.
\end{abstract}

\section{Introduction}

For a family $\mathcal F$ of graphs, $\ex(n,\mathcal F)$ denotes the maximum number of edges in an $n$-vertex graph that contains no member of $\mathcal F$ as a subgraph. The function $\ex(n,\{C_3,C_4\})$, the maximum number of edges in an $n$-vertex graph of girth at least five, has been studied since a paper of Erd\H{o}s from 1938~\cite{Erd38}. Let $z(n,C_4)$ be the maximum number of edges in an $n$-vertex \emph{bipartite} graph without four-cycles. Bipartite graphs have no triangles, so
\begin{equation}\label{eq:trivial-lower}
\ex(n,\{C_3,C_4\})\ \ge\ z(n,C_4).
\end{equation}
The incidence graph of a projective plane of order $q$ has $2(q^2+q+1)$ vertices, $(q+1)(q^2+q+1)$ edges and girth six. Together with the upper bound of K\H{o}v\'ari, S\'os and Tur\'an~\cite{KST54} and Reiman~\cite{Rei58}, and the density of the primes, it gives
\[
z(n,C_4)=(1+o(1))\,(n/2)^{3/2};
\]
see~ \cite[Proposition~1.4]{KSV13}.   On the other hand $\ex(n,C_4)=(\tfrac12+o(1))\,n^{3/2}$, by~\cite{KST54,Rei58} and the polarity graphs of Erd\H{o}s, R\'enyi, S\'os~\cite{ERS66}. Therefore
\begin{equation}\label{eq:sandwich}
(1+o(1))\,(n/2)^{3/2}\ \le\ \ex(n,\{C_3,C_4\})\ \le\ (\sqrt2+o(1))\,(n/2)^{3/2}.
\end{equation}
  Erd\H{o}s~\cite{Erd38,Erd75} conjectured that the lower bound is asymptotically correct; the conjecture is restated by Erd\H{o}s and Simonovits~\cite{ES82}, and it is Problem~\#573 in Bloom's collection of Erd\H{o}s problems~\cite{Blo}.

\begin{conjecture}[Erd\H{o}s]\label{conj:erdos}
$\ex(n,\{C_3,C_4\})=(1+o(1))\,z(n,C_4)$.
\end{conjecture}

The conjecture belongs to a broader theme in extremal graph theory: forbidding short odd cycles together with a bipartite graph often forces extremal graphs to be essentially bipartite. Erd\H{o}s and Simonovits~\cite{ES82} proved that $\ex(n,\{C_4,C_5\})=(n/2)^{3/2}+O(n)$; thus forbidding the pentagon instead of the triangle makes the bipartite bound tight. They conjectured that for every family $\mathcal F$ of bipartite graphs there is an odd $k$ with $\ex(n,\mathcal F\cup\{C_3,C_5,\dots,C_k\})\sim\ex(n,\mathcal F\cup\{\text{all odd cycles}\})$. Keevash, Sudakov and Verstra\"ete~\cite{KSV13} and Allen, Keevash, Sudakov and Verstra\"ete~\cite{AKSV14} confirmed this for several families. For $\mathcal F=\{K_{2,t}\}$ and $\mathcal F=\{K_{3,3}\}$, they showed that forbidding a single cycle of odd length at least five suffices. They also showed that triangles behave differently: for every $t\in\mathbb N$,
\[
\liminf_{n\to\infty}\frac{\ex(n,\{C_3,K_{2,2t+1}\})}{z(n,K_{2,2t+1})}\ \ge\ \frac{t+1}{\sqrt{t(t+2)}}>1 .
\]
In light of this they made the opposite conjecture to Erd\H{o}s's~\cite[Conjecture~1.7]{AKSV14}.

\begin{conjecture}[Allen, Keevash, Sudakov, Verstra\"ete]\label{conj:aksv}
\[
\liminf_{n\to\infty}\frac{\ex(n,\{C_3,C_4\})}{z(n,C_4)}>1 .
\]
\end{conjecture}

The upper bound in~\eqref{eq:sandwich} is also related to Moore graphs. A graph of girth at least five and minimum degree $d$ has at least $d^2+1$ vertices, and graphs attaining this bound are the Moore graphs of diameter two. They are $d$-regular on $n=d^2+1$ vertices, so they have $\tfrac12 n\sqrt{n-1}=(\sqrt2-o(1))(n/2)^{3/2}$ edges. Hoffman and Singleton~\cite{HS60} proved that such graphs exist only for $d\in\{2,3,7,57\}$. The cases $d=2,3,7$ are the pentagon, the Petersen graph and the Hoffman--Singleton graph. Whether a Moore graph of degree $57$ on $3250$ vertices exists is a well-known open problem.
The existence of the Hoffman--Singleton graph and the possible existence of the fourth Moore graph show that, at specific orders, a girth-five graph can be significantly denser than bipartite ones. On the other hand, a finite  family says nothing about the asymptotics.

 Parsons~\cite{Par76} found large triangle-free induced subgraphs of the orthogonal polarity graph of $\mathrm{PG}(2,q)$ half a century ago, and for infinitely many $n$ these give girth-five graphs with $z(n,C_4)+\Omega(n)$ edges. Chung and Graham~\cite{CG98} asked whether $\ex(n,\{C_3,C_4\})=(n/2)^{3/2}+O(n)$. Ma and Yang~\cite{MY25} answered this in the negative: they proved
\[
\ex(n,\{C_3,C_4\})\ \ge\ z(n,C_4)+c\,n^{5/4}
\]
for an absolute constant $c>0$ and every $n\ge 7$. Their construction starts from an extremal bipartite $C_4$-free graph with parts $X$ and $Y$ and a vertex $u\in X$. For every neighbour $u_i$ of $u$, they delete all edges at $u_i$ and place a graph of girth five inside the neighbourhood $N(u_i)\subseteq X$. The present construction is based on the same principle of \emph{deleting} part of a bipartite incidence structure and \emph{inserting} edges inside one side. To gain a constant factor, however, the deletion and the insertion have to be \textit{global}, in contrast with  Ma and Yang's approach, and they have to be controlled algebraically.

Another natural route starts from the polarity graph, which is $C_4$-free with $(\tfrac12+o(1))n^{3/2}$ edges, and looks for a large triangle-free induced subgraph. Parsons's graphs arise in this way. The maximum order of such subgraphs has been studied by Mubayi and Williford~\cite{MW07} for the Erd\H{o}s--R\'enyi orthogonal polarity graph, and by Mattheus and Pavese~\cite{MP18} for other families of polarity graphs.  

Very recently Howe, Huffman, Kohlmeyer and Kruer~\cite{HHKK26} posted a manuscript on the Hexagon platform.  It announces the existence of $\{C_3,C_4\}$-free graphs on $\tfrac{1307}{659}q^2-q$ vertices, for $q=659^h$, whose edge counts exceed $(n/2)^{3/2}$ by a factor tending to roughly $1.000045$.   However, a single sparse sequence of orders bounds the $\limsup$ and not the $\liminf$ in Conjecture \ref{conj:aksv}.
 
Our main result proves Conjecture \ref{conj:aksv}, and therefore disproves Conjecture \ref{conj:erdos} in a strong sense.

\begin{theorem}\label{thm:main}
For every sufficiently large $n$ there is a graph $G_n$ on $n$ vertices of girth at least five with
\[
e(G_n)\ \ge\ (\rho-o(1))\Big(\frac n2\Big)^{3/2},\qquad \text{ where   } \ 
\rho=\frac{164}{175}\Big(\frac{70}{67}\Big)^{3/2}>1.000784.
\]
Consequently
\[
\liminf_{n\to\infty}\frac{\ex(n,\{C_3,C_4\})}{z(n,C_4)}\ \ge\ \rho>1 .
\]
\end{theorem}

\cref{thm:main} follows from an exact finite construction.

\begin{theorem}\label{thm:finite}
Let $t\ge 2$ be an integer and let $q$ be a prime power with $q\equiv 1\pmod{5t}$. There is a graph $G(q,t)$ of girth at least five with
\[
|V(G(q,t))|=\Big(2-\frac{3}{5t}\Big)\,q(q-1),\qquad e(G(q,t))=\Big(1-\frac{11}{25t}\Big)\,q(q-1)^2 .
\]
\end{theorem}

The choice $t=7$ maximises the resulting edge density, hence \cref{thm:finite} in turn proves \cref{thm:main}, with respect to the distribution of prime numbers.

\subsection{The idea of the construction}\label{sec:idea}
Take the points $(x,y)$ of the affine plane $\Fq^2$ with $x\neq0$, i.e.\ the points of the $q-1$ vertical lines other than the $y$-axis, and the $q(q-1)$ lines $y=ax+b$ with $a\neq 0$. Their incidence graph is $(q-1)$-regular, bipartite and $C_4$-free on $2q(q-1)$ vertices. As it is gained  from the incidence graph of the projective plane $\mathrm{PG}(2,q)$ by the deletion of $O(q)$ vertices, its density is $(1-o(1))(n/2)^{3/2}$. In order to exceed this density, one has to add edges between  the vertices. However, any new edge $PQ$ connecting two points closes a triangle with the line through $P$ and $Q$, and two new edges $PM$ and $MQ$ close a four-cycle with the line through $P$ and $Q$, thus some lines have to be removed beforehand.

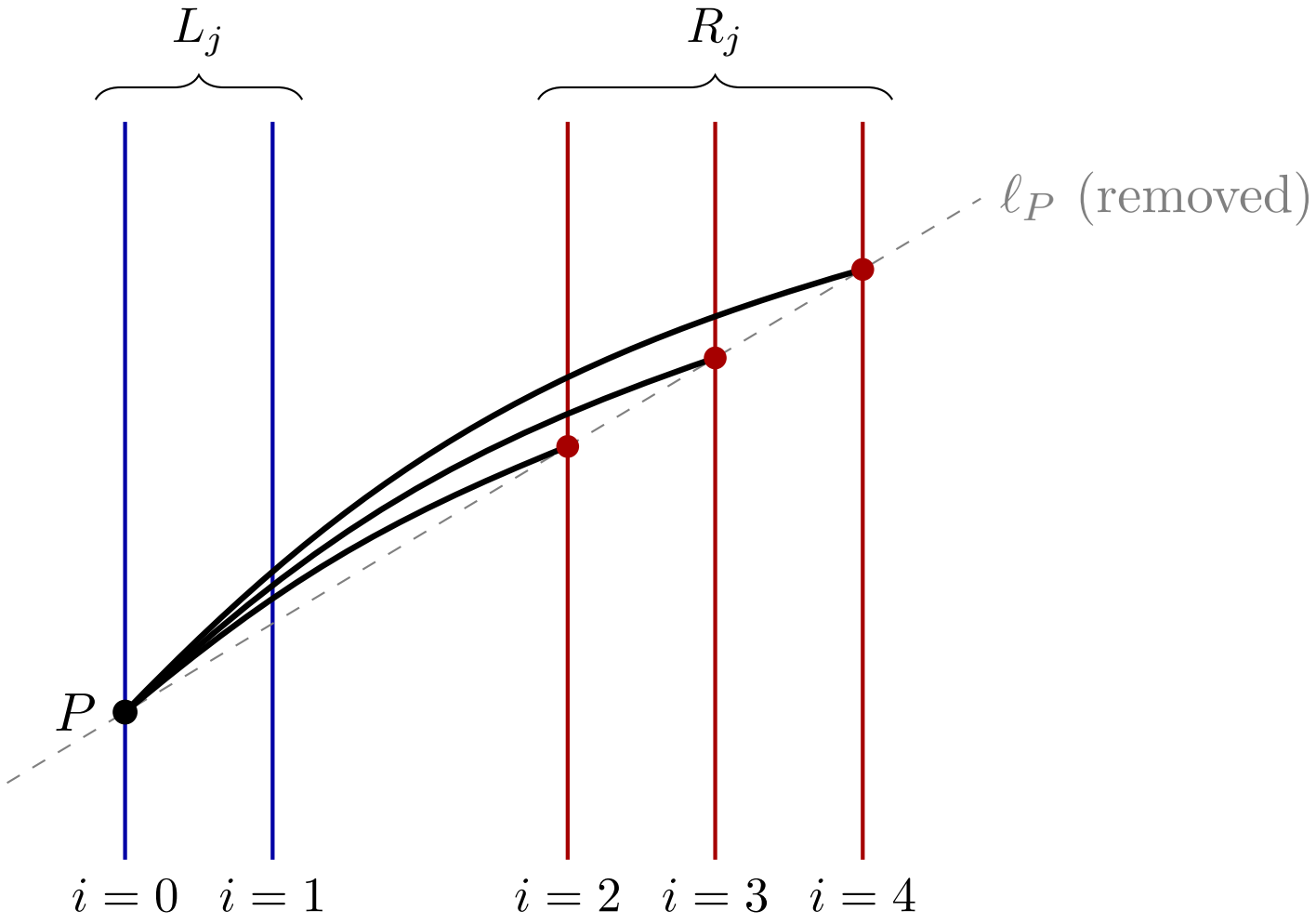
\begin{figure}[ht]
\centering
\begin{tikzpicture}[scale=1.05]
  \foreach \x/\lab in {1/0,2/1} {
    \draw[thick,blue!65!black] (\x,0) -- (\x,5);
    \node[below] at (\x,0) {\small $i=\lab$};
  }
  \foreach \x/\lab in {4/2,5/3,6/4} {
    \draw[thick,red!65!black] (\x,0) -- (\x,5);
    \node[below] at (\x,0) {\small $i=\lab$};
  }
  \draw[decorate,decoration={brace,amplitude=5pt}] (0.8,5.15) -- (2.2,5.15) node[midway,above=5pt] {\small $L_j$};
  \draw[decorate,decoration={brace,amplitude=5pt}] (3.8,5.15) -- (6.2,5.15) node[midway,above=5pt] {\small $R_j$};
  \draw[dashed,gray] (0.2,0.52) -- (6.8,4.48);
  \node[gray,right] at (6.8,4.48) {$\ell_P$ (removed)};
  \foreach \x/\y/\b in {4/2.8/9,5/3.4/12,6/4.0/15} {
    \draw[very thick] (1,1) to[bend left=\b] (\x,\y);
    \fill[red!65!black] (\x,\y) circle (2.2pt);
  }
  \fill (1,1) circle (2.4pt) node[left=2pt] {$P$};
\end{tikzpicture}
\caption{One block, drawn schematically with $h=1$, so that each level consists of one vertical line. The left point $P$ is joined to the points of the right vertical lines of its block that lie on its private line $\ell_P$. This line has colour $0$ or $4t$ and is not a vertex of $G(q,t)$.}
\label{fig:block}
\end{figure}

We group the vertical lines by their $x$-coordinate and the other lines by their slope, using a multiplicative character of order $5t$. Three classes of lines are deleted and two are thinned, and inside each group of vertical lines new edges are inserted between points along deleted lines (\cref{fig:block}). A new edge can close a triangle or a four-cycle only together with a line whose slope is a product or quotient of $x$-coordinates. The colour of such a line is therefore determined by the colours of the vertical lines involved. Hence all these dangerous lines fall into a few colour classes, and these are exactly the classes we delete or thin out.

\medskip\noindent\emph{Organisation.} \cref{sec:construction} defines $G(q,t)$ and counts its vertices and edges. \cref{sec:proofs} proves that its girth is five and deduces \cref{thm:main}.

\section{The construction}\label{sec:construction}

\subsection{Parameters and the colouring}
Fix an integer $t\ge2$ and a prime power $q\equiv1\pmod{5t}$. Let $g$ be a generator of the cyclic group $\Kx$, and put
\[
h=\frac{q-1}{5t}.
\]
Define the \emph{colouring}
\[
c\colon \Kx\to\Zt,\qquad c(g^m)=m \pmod {5t} .
\]
It is well defined because $5t\mid q-1$. It is a surjective homomorphism, so $c(uv)=c(u)+c(v)$ and $c(u^{-1})=-c(u)$, and every colour class $c^{-1}(r)$ has exactly $h$ elements.

\smallskip\noindent  Every $r\in\Zt$ can be written uniquely as
\[
r=j+it,\qquad j\in\{0,1,\dots,t-1\},\ i\in\{0,1,2,3,4\}.
\]
We call $j$ the \emph{block} and $i$ the \emph{level} of $r$. Block and level of $u\in\Kx$ are those of $c(u)$. Levels $0,1$ are \emph{left} levels and levels $2,3,4$ are \emph{right} levels. Note that $c(g^j)=j$. Note also that the element $mt\in\Zt$ depends only on $m\bmod 5$, so we can compute with multiples of $t$ modulo $5$.  
 
  For $x\in\Fq$ let $\ell_x=\{(x,y):y\in\Fq\}$ be the \emph{vertical line} through $(x,0)$. For $a\in\Kx$ and $b\in\Fq$ let
\[
[a,b]=\{(x,y)\in\Fq^2:\ y=ax+b\}
\]
be the line of slope $a$ and intercept $b$.
The \emph{colour} of the line $[a,b]$ is $c(a)$. The colour, block and level of the vertical line $\ell_x$ ($x\ne0$), and of every point on it, are those of $x$.

\subsection{Vertices and edges of $G$}
The graph $G=G(q,t)$ has two kinds of vertices.

\noindent $\bullet$ \smallskip\noindent\emph{Vertices corresponding to points.} $\cP=\Kx\times\Fq=\bigcup_{x\in\Kx}\ell_x$, the points of the $q-1$ vertical lines other than the $y$-axis. For a block $j$ let
\[
L_j=\bigcup_{\substack{x \text{ of block } j\\ \text{level }0\text{ or }1}} \ell_x,
\qquad
R_j=\bigcup_{\substack{x \text{ of block } j\\ \text{level }2,3\text{ or }4}} \ell_x .
\]
These are the \emph{left} and \emph{right} points of block $j$. Thus $L_j$ is the union of $2h$ vertical lines and $R_j$ is the union of $3h$ vertical lines, and $\cP=\bigcup_j (L_j\cup R_j)$.

\noindent $\bullet$ \smallskip\noindent\emph{Vertices corresponding to lines.} $\cL=\{[a,b]:\ a\in\Kx,\ b\in\Fq,\ c(a)\notin\{0,2t,4t\}\}$.

\smallskip
A colour that is not a multiple of $t$ is called \emph{generic}; every line of generic colour belongs to $\cL$.

\bigskip

\noindent Next we define the edge set. We will have two kinds of edges, as follows.

\noindent $\bullet$ \smallskip\noindent\emph{ Incidence edges.} A point $P\in\cP$ and a line $[a,b]\in\cL$ are adjacent if $P\in[a,b]$, except that lines of colour $t$ are not joined to points of level $1$, and lines of colour $3t$ are not joined to points of level $0$. The rule is summarised in \cref{tab:lines}.

\begin{table}[ht]
\centering
\begin{tabular}{@{}lll@{}}
\toprule
colour $c(a)$ of $[a,b]$ & line vertex & levels of the points joined to $[a,b]$\\
\midrule
$0,\ 2t,\ 4t$ & removed & ---\\
$t$ & kept & $0,2,3,4$\\
$3t$ & kept & $1,2,3,4$\\
generic & kept & $0,1,2,3,4$\\
\bottomrule
\end{tabular}
\caption{Which incidences are kept. The rule is the same in every block.}
\label{tab:lines}
\end{table}

\noindent $\bullet$ \smallskip\noindent\emph{ Internal edges.} For every block $j$, a left point $P=(x,y)\in L_j$ and a right point $Q=(x',y')\in R_j$ are adjacent if
\begin{equation}\label{eq:internal}
y'-y=g^j\,\frac{x'-x}{x}.
\end{equation}

\begin{remark}[The private line]\label{rem:private}
Condition~\eqref{eq:internal} says that $Q$ lies on the line through $P$ of slope $g^j/x$, namely
\[
\ell_P=[\,g^j/x,\ y-g^j\,].
\]
We call $\ell_P$ the \emph{private line} of the left point $P$. If $P$ has level $i\in\{0,1\}$, then  the colour of $\ell_P$ is $-it\in\{0,4t\}$. Hence $\ell_P\notin\cL$: private lines are removed lines.
\end{remark}

\begin{remark}[Matchings between vertical lines]\label{rem:matchings}
Let $\ell_x\subseteq L_j$ and $\ell_{x'}\subseteq R_j$. Then $x\neq x'$, because the levels differ. By~\eqref{eq:internal} the internal edges between $\ell_x$ and $\ell_{x'}$ form the perfect matching $(x,y)\mapsto\big(x',\,y+g^j(x'-x)/x\big)$. Hence a left point has exactly one internal neighbour on each of the $3h$ right vertical lines of its block, all on its private line. A right point $Q=(x',y')$ has exactly one internal neighbour on each of the $2h$ left vertical lines of its block. These neighbours lie on the hyperbola $y=(y'+g^j)-g^jx'/x$.
\end{remark}

\begin{remark}[Removed lines become stars]\label{rem:stars}
Let $[a,b]$ be a line with $c(a)\in\{0,4t\}$. For each block $j$, the point $P_j=(g^j/a,\ b+g^j)$ has block $j$ and level $0$ (if $c(a)=0$) or $1$ (if $c(a)=4t$), and $\ell_{P_j}=[a,b]$. Conversely, every left point $P$ with $\ell_P=[a,b]$ is one of these $t$ points. So the construction can also be described as follows. Each line of colour $0$ or $4t$ is removed. In each block $j$, the point $P_j$ of the removed line keeps its edges to the $3h$ points of the line that lie in $R_j$. In this way the removed line is replaced by $t$ stars with $3h$ edges each.
\end{remark}

\begin{lemma}\label{lem:count}
$|V(G(q,t))|=\big(2-\frac{3}{5t}\big)q(q-1)$ and $e(G(q,t))=\big(1-\frac{11}{25t}\big)q(q-1)^2$.
\end{lemma}

\begin{proof}
There are $|\cP|=q(q-1)$ points. Lines use $5t-3$ of the $5t$ colours, each colour class contains $h$ slopes, and each slope gives $q$ lines. Hence $|\cL|=(5t-3)hq=(1-\frac{3}{5t})q(q-1)$.

We count edges in units of $qh^2$, using $q-1=5th$. Each line meets each of the $5th$ vertical lines of $\cP$ exactly once. \Cref{tab:count} lists the contributions. Each of the $hq$ lines of colour $t$ loses its points on the $th$ vertical lines of level $1$, and the same holds for colour $3t$ and level $0$. By \cref{rem:matchings}, each of the $t$ blocks contains $2h\cdot 3h$ pairs of a left and a right vertical line, and each pair carries $q$ internal edges.

\begin{table}[ht]
\centering
\begin{tabular}{@{}lr@{}}
\toprule
contribution & edges, in units of $qh^2$\\
\midrule
incidences of all lines in $\cL$ & $(5t-3)\cdot 5t$\\
removed at colour $t$ (level $1$) & $-t$\\
removed at colour $3t$ (level $0$) & $-t$\\
internal edges & $6t$\\
\midrule
total & $25t^2-11t$\\
\bottomrule
\end{tabular}
\caption{The edge count of $G(q,t)$.}
\label{tab:count}
\end{table}

Thus $e(G)=(25t^2-11t)qh^2=(1-\frac{11}{25t})q(q-1)^2$.
\end{proof}

\section{Proofs}\label{sec:proofs}

 We need a technical lemma first that will be crucial in order to derive the girth of the graph.

\begin{lemma}\label{lem:key}
Let $P_1=(x_1,y_1)$ and $P_2=(x_2,y_2)$ be distinct left points of block $j$, of levels $i_1,i_2$, with a common internal neighbour $Q=(x',y')$ of level $k$. Then $x_1\ne x_2$, and the line through $P_1$ and $P_2$ has slope and colour
\[
a=\frac{g^j x'}{x_1x_2},\qquad c(a)=(k-i_1-i_2)\,t .
\]
Moreover, two distinct left points have at most one common internal neighbour.
\end{lemma}

\begin{proof}
By~\eqref{eq:internal}, $y'-y_s=g^jx'/x_s-g^j$ for $s=1,2$. Subtracting gives
\begin{equation}\label{eq:difference}
y_2-y_1=g^jx'\Big(\frac1{x_1}-\frac1{x_2}\Big)=g^jx'\,\frac{x_2-x_1}{x_1x_2}.
\end{equation}
If $x_1=x_2$, then $y_1=y_2$, contradicting $P_1\ne P_2$. Hence $x_1\ne x_2$, and the slope of $P_1P_2$ is $(y_2-y_1)/(x_2-x_1)=g^jx'/(x_1x_2)$. Its colour is
\[
c(g^j)+c(x')-c(x_1)-c(x_2)=j+(j+kt)-(j+i_1t)-(j+i_2t)=(k-i_1-i_2)\,t .
\]
For the last claim, let $P_1\ne P_2$ be left points. If $x_1=x_2$, they have no common neighbour by the argument above. Otherwise~\eqref{eq:difference} determines $x'$, and then~\eqref{eq:internal} determines $y'$.
\end{proof}

Next, we show that neither $C_3$ nor $C_4$ is contained in $G$.

\begin{proposition}\label{prop:triangle}
$G(q,t)$ contains no triangle.
\end{proposition}

\begin{proof}
The set $\cL$ is independent. The points span a bipartite graph with parts $\bigcup_jL_j$ and $\bigcup_jR_j$. Hence a triangle would consist of a line $\ell\in\cL$ and an internal edge $PQ$ with $P\in L_j$ and $Q\in R_j$ such that $P,Q\in\ell$. Since $Q\in\ell_P$, we have $\ell=\ell_P$. But $\ell_P\notin\cL$ by \cref{rem:private}.
\end{proof}

\begin{proposition}\label{prop:c4}
$G(q,t)$ contains no four-cycle.
\end{proposition}

\begin{proof}
Let $C$ be a four-cycle. Since $\cL$ is independent, $C$ contains at most two line vertices, and if it contains two, they are opposite on $C$.

\textbf{Case 1.} \emph{$C$ contains two line vertices.} Then $C=\ell'P\ell''Q$, where the distinct points $P$ and $Q$ both lie on the distinct lines $\ell'$ and $\ell''$. This contradicts the axioms of an affine plane.

\textbf{Case 2.} \emph{$C$ contains no line vertex.} Then $C$ consists of internal edges. It lies in a single block and alternates between $L_j$ and $R_j$, so two distinct left points have two common internal neighbours. This contradicts \cref{lem:key}.

\textbf{Case 3. }\emph{$C$ contains one line vertex.} Then $C=\ell P_1MP_2$, where $P_1MP_2$ is a path of internal edges and $\ell\in\cL$ is joined to both $P_1$ and $P_2$.

If $M$ is a left point, then $P_1$ and $P_2$ are distinct points of $\ell_M$ and of $\ell$, so $\ell=\ell_M\notin\cL$ by \cref{rem:private}. This is a contradiction.

If $M$ is a right point, say of block $j$ and level $k$, then $P_1$ and $P_2$ are left points of block $j$, of levels $i_1,i_2$. By \cref{lem:key}, $\ell$ has colour $rt$ with $r\equiv k-i_1-i_2\pmod 5$. Since $\ell\in\cL$, we have $r\in\{1,3\}$ (\cref{tab:lines}). If $r=1$, then $\ell$ is joined to left points of level $0$ only, so $i_1=i_2=0$ and $k\equiv1$. If $r=3$, then $\ell$ is joined to left points of level $1$ only, so $i_1=i_2=1$ and $k\equiv 3+2\equiv 0$. Both contradict $k\in\{2,3,4\}$.
\end{proof}

\begin{proof}[Proof of \cref{thm:finite}]
Combine \cref{lem:count} with \cref{prop:triangle,prop:c4}.
\end{proof}

\begin{proof}[Proof of \cref{thm:main}]
Let $t=7$. We need prime powers $q\equiv1\pmod{35}$ whose consecutive ratios tend to $1$. By the prime number theorem for arithmetic progressions (see e.g.~\cite{Dav80}), the number of primes $p\le X$ with $p\equiv1\pmod{35}$ is $(1+o(1))X/(24\log X)$. Hence for every $\varepsilon>0$ and every sufficiently large $X$ there is such a prime in $((1-\varepsilon)X,X]$.

Given a large $n$, let $q$ be the largest prime with $q\equiv1\pmod{35}$ and $q\le\sqrt{35n/67}$. Then
\[
n_q=\frac{67}{35}\,q(q-1)<\frac{67}{35}\,q^2\le n,
\]
and $q=(1-o(1))\sqrt{35n/67}$, so $n_q=(1-o(1))\,n$. Let $G_n$ be $G(q,7)$ together with $n-n_q$ isolated vertices.   Thus
\[
e(G_n)=\rho\,\sqrt{1-\tfrac1q}\,\Big(\frac{n_q}{2}\Big)^{3/2}=(\rho-o(1))\Big(\frac n2\Big)^{3/2}.
\]
Finally $z(n,C_4)\le(1+o(1))(n/2)^{3/2}$, hence $\liminf_{n}\ex(n,\{C_3,C_4\})/z(n,C_4)\ge\rho$.
\end{proof}

\section*{Declaration on the use of  AI}
The overall strategy of the construction is due to the author: perturbing the
incidence graph of a projective plane over a finite field by globally, deleting suitable classes of lines, and
inserting edges among the points along deleted lines. The exact deletion and
insertion rules (\cref{tab:lines} and~\eqref{eq:internal}) were found with the
assistance of ChatGPT. The manuscript was
checked by an AI assistant, and parts of the text were revised
and completed following its suggestions.  The
author has verified all statements and proofs in the paper and takes full
responsibility for its content.

\footnotesize

\end{document}